\documentclass[11pt]{amsart}
\usepackage[T1]{fontenc}
\usepackage[utf8]{inputenc}
\usepackage{lmodern}
\usepackage{amssymb}
\usepackage{microtype}
\usepackage[margin=1.1in]{geometry}
\usepackage{parskip}
\usepackage[dvipsnames]{xcolor}
\definecolor{navy}{HTML}{0A2A6E}
\usepackage{tikz}
\usetikzlibrary{arrows.meta,calc,decorations.markings,decorations.pathreplacing,positioning,shapes.geometric,shapes.misc,fit,backgrounds}
\usepackage{booktabs}
\usepackage{array}
\usepackage{enumitem}
\usepackage{cite}
\usepackage[
  colorlinks=true,
  linkcolor=navy,
  citecolor=navy,
  urlcolor=navy,
  pdftitle={Irrotational T0-quasi-metric spaces},
  pdfauthor={Yae U. Gaba},
  pdfsubject={54E35, 54E50, 54E15, 55N05, 05C22},
  pdfkeywords={quasi-metric space; T0-quasi-metric; irrotational; coboundary; 1-cochain; potential decomposition; weightable quasi-metric; q-hyperconvex hull; Isbell hull; gain graph}
]{hyperref}

\newtheorem{theorem}{Theorem}[section]
\newtheorem{proposition}[theorem]{Proposition}

\theoremstyle{definition}
\newtheorem{definition}[theorem]{Definition}
\newtheorem{example}[theorem]{Example}
\newtheorem{question}[theorem]{Question}
\theoremstyle{remark}
\newtheorem{remark}[theorem]{Remark}

\newcommand{\RR}{\mathbb{R}}
\newcommand{\NN}{\mathbb{N}}
\newcommand{\ZZ}{\mathbb{Z}}

\newcommand{\ds}{d^{\mathrm{s}}}
\newcommand{\dinv}{d^{-1}}

\newcommand{\asym}{\delta}
\newcommand{\pot}{f}
\newcommand{\sym}{s}
\numberwithin{equation}{section}

\title[Irrotational $T_0$-quasi-metric spaces]{Irrotational $T_0$-quasi-metric spaces}

\author{Ya\'e U.~Gaba}
\address{AI Research and Innovation Nexus for Africa (AIRINA Labs), AI.Technipreneurs, Cotonou, B\'enin; Sefako Makgatho Health Sciences University (SMU), Pretoria, South Africa; African Center for Advanced Studies (ACAS), Yaound\'e, Cameroun}
\email{yaeulrich.gaba@gmail.com}


\begin{document}

\begin{abstract}
A $T_0$-quasi-metric space $(X, d)$ is \emph{irrotational} when the asymmetry $\asym(x, y) = d(x, y) - d(y, x)$ is an exact $1$-cochain on the complete graph $K_X$. We give three equivalent descriptions --- vanishing of every signed cycle sum, existence of a global real potential $\pot \colon X \to \RR$ with $\asym(x, y) = \pot(y) - \pot(x)$, and a drift-plus-symmetric decomposition $d(x, y) = \tfrac{1}{2}(\pot(y) - \pot(x)) + \sym(x, y)$ with $\sym(x,y) = \tfrac{1}{2}(d(x,y) + d(y,x))$ the symmetric average --- and show that the class coincides with the weakly weighted class of Castellano, Giordano Bruno, and Zava; the cohomological framing and the structural theorems it enables are the contribution. We locate weightable quasi-metrics as the sign-constrained fragment and record the minimal rotational obstruction as a three-point triangle with distances in $\{1,2\}$. The class is closed under sum products, with a sharp coordinate-coherence condition characterising closure under max products. On finite spaces the per-point signed asymmetry sum collapses to a potential gradient; under a bounded-below potential the space is Smyth-complete when its symmetric part is a complete metric. Five open questions close the paper, including the failure of closure under the $q$-hyperconvex (Isbell) hull: the hull of a two-point irrotational space is a max product of upper quasi-metrics and is therefore rotational, so the natural conditions restoring closure are left as a research direction.
\end{abstract}

\maketitle

\section{Introduction}\label{sec:intro}

Take three cities on a one-way road network: $A$, $B$, $C$. The directed travel time from $A$ to $B$ need not equal the reverse, and the signed excess $d(A, B) - d(B, A)$ records the net directional bias of the arc. What happens when you traverse a cycle $A \to B \to C \to A$ and tally the signed excesses? In the simplest case, with a road network whose altitude differences are the only source of asymmetry, the cycle sum vanishes: going up the same amount you must come down. If the asymmetry is more complex, with separate one-way constraints on each arc, the cycle sum can be non-zero, and no scalar altitude field can recover all the signed excesses from vertex values alone.

This is not a curiosity of road networks. The same structure arises wherever a $T_0$-quasi-metric space has non-trivial asymmetry: the signed function $\asym(x, y) = d(x, y) - d(y, x)$ defines a real-valued $1$-cochain on the complete graph $K_X$, and the cycle-sum test is exactly the cohomological criterion for exactness. If every cycle sum vanishes, the asymmetry is globally the gradient of a potential; if some cycle has non-zero sum, no potential exists and the asymmetry carries genuinely rotational information not captured by any scalar on the vertices.

The question has practical significance within the quasi-metric programme. The class of \emph{weightable} quasi-metrics, introduced by K\"unzi and Vajner~\cite{KunziVajner1994} and developed by Vitolo~\cite{Vitolo1999}, consists precisely of those for which the asymmetry is controlled by a nonnegative weight function $w$: $d(x, y) + w(x) = d(y, x) + w(y)$. Setting $\pot := w$ shows that every weightable quasi-metric is irrotational. Castellano, Giordano Bruno, and Zava~\cite{CastellanoGiordanoBrunoZava2023} recently enlarged the class by dropping the sign constraint on $w$, arriving at \emph{weakly weighted} quasi-metrics. In both cases the structural content of the class has been studied from the angle of the weight function; the cohomological angle, via exact $1$-cochains on $K_X$, gives a third independent characterisation of the same class and opens a route to structural theorems via the closure properties of exact cochains.

The asymmetry of a $T_0$-quasi-metric $d$ on $X$ is captured by the function
\[
\asym(x, y) = d(x, y) - d(y, x), \qquad x, y \in X.
\]
This function is antisymmetric in its arguments, vanishes on the diagonal, and vanishes identically precisely when $d$ is a metric. Away from that degenerate case, $\asym$ is the structured content of the data that a symmetrisation such as $\ds(x, y) = \max\!\left\lbrace d(x, y),\ d(y, x) \right\rbrace$ discards. The question treated here is when this structured part is \emph{exact}, in the sense of simplicial cohomology: when can the signed function $\asym$ on ordered pairs be written as $\pot(y) - \pot(x)$ for a scalar potential $\pot \colon X \to \RR$?

The question has a clean combinatorial shadow. Viewing $\asym$ as a real-valued $1$-cochain on the complete graph $K_X$, exactness is equivalent to the vanishing of every signed cycle sum
\begin{equation}\label{eq:cycle-sum}
\asym(x_0, x_1) + \asym(x_1, x_2) + \cdots + \asym(x_{n-1}, x_0) = 0.
\end{equation}
This is the $(\RR,+)$-gain specialisation of Zaslavsky's balance condition on gain graphs~\cite{Zaslavsky1989}, with the earlier sign-graph case ($\{\pm1\}$-gain) of~\cite{Zaslavsky1982} as predecessor. We call $(X, d)$ \emph{irrotational} when \eqref{eq:cycle-sum} holds for every finite closed loop, and \emph{rotational} otherwise.

The term is deliberate. In continuous electromagnetism, a vector field is irrotational when its curl vanishes, equivalently when it is the gradient of a scalar potential on simply-connected domains. The discrete field $\asym$ on $K_X$ plays the same role here: irrotationality is exactness of $\asym$ as a $1$-cochain, and the potential $\pot$ is its primitive. The symmetric part of $d$ is then free to carry whatever pseudo-isotropic geometry survives after the drift has been subtracted out.

Figure~\ref{fig:decomposition} summarises the picture: each ordered edge of $K_X$ carries a signed asymmetry $\asym(x, y)$, and irrotationality asks that these signs integrate consistently to a vertex-valued potential.

\begin{figure}[ht]
\centering
\begin{tikzpicture}[scale=1.0,
  pt/.style={circle, fill=navy, inner sep=1.5pt},
  dir/.style={-{Latex[length=2mm, width=2mm]}, thick},
  lbl/.style={font=\small}]
  \node[pt, label=below:$x$] (x) at (0, 0) {};
  \node[pt, label=below:$y$] (y) at (4, 0) {};
  \draw[dir, navy] (x) to[bend left=18] node[lbl, above]{$d(x,y)$} (y);
  \draw[dir, navy] (y) to[bend left=18] node[lbl, below]{$d(y,x)$} (x);
  \node[lbl] at (2, -1.6) {$\asym(x,y) = d(x,y) - d(y,x) = \pot(y) - \pot(x)$};
  \node[lbl] at (2, -2.3) {$\sym(x,y) = \tfrac{1}{2}\!\left(d(x,y) + d(y,x)\right)$};
\end{tikzpicture}
\caption{The signed-edge picture on a single ordered pair. Irrotationality asserts that the signed quantity $\asym$ integrates to a vertex-valued potential $\pot$, while the symmetric average $\sym$ absorbs all isotropic content of $d$.}
\label{fig:decomposition}
\end{figure}

Three strands motivate the study. First, among $T_0$-quasi-metrics, weightable ones~\cite{KunziVajner1994,Vitolo1999} are precisely those for which $d(x, y) + w(x) = d(y, x) + w(y)$ for a weight $w \colon X \to [0, \infty)$; setting $\pot := w$ shows every weightable quasi-metric is irrotational (we verify this explicitly in Proposition~\ref{prop:weightable}). Castellano, Giordano Bruno, and Zava~\cite{CastellanoGiordanoBrunoZava2023} drop the sign constraint on $w$ to define \emph{weakly weighted} quasi-metrics by the same equality for $w \colon X \to \RR$; the irrotational condition studied here asks for a potential $\pot \colon X \to \RR$ in exactly this generalised sense, so (b) of Theorem~\ref{thm:potential} below reproduces their definition verbatim. The three new descriptions, and the structural theorems that depend on them, are the content of the paper.

Second, the hull theory of Kemajou--K\"unzi--Olela Otafudu~\cite{KemajouKunziOtafudu2012}, further developed in~\cite{KunziOtafudu2012,AgyingiHaihamboKunzi2013,KunziKivuvu2009}, asks which structural features of a $T_0$-quasi-metric space $X$ are inherited by its $q$-hyperconvex hull $Q(X)$. For irrotationality the answer is negative in general: the hull of the two-point irrotational space with $d(a,b)=1, d(b,a)=2$ is $q$-isometric to a max product of upper quasi-metrics on $[0,1] \times [0,2]$, and Example~\ref{ex:max-rect} shows such max products carry rotational triangles. We record this failure in Question~\ref{q:hull-closure} of Section~\ref{sec:open}; identifying the natural hypothesis on $(X, d)$ under which irrotationality does pass to $Q(X)$ is an open problem.

Third, the condition is the natural global integrability condition for a signed per-point summary of the asymmetry on finite $(X, d)$: the sum $\ell(x) = \sum_{y} \asym(x, y)$ collapses to the potential gradient $\ell(x) = n\!\left(\overline{\pot} - \pot(x)\right)$ exactly when $(X, d)$ is irrotational (Theorem~\ref{thm:penchant-identity}). Outside irrotationality this signed sum carries strictly more information than any scalar potential could.

The paper develops these three strands into a self-contained theory. It proves the equivalence of three descriptions of irrotationality on arbitrary $T_0$-quasi-metric spaces: the vanishing of all signed cycle sums, the existence of a global real potential, and the drift-plus-symmetric decomposition $d = \tfrac{1}{2}(\pot(y) - \pot(x)) + \sym$ with $\sym$ the arithmetic mean of $d$ and its conjugate. It identifies weightable quasi-metrics as the sign-constrained fragment of the class and supplies the minimal rotational obstruction as a three-point directed triangle with distance matrix $(1, 2)$. It proves closure of the class under sum products and characterises the failure of closure under max products. It records the finite-set identity collapsing the per-point signed sum to a potential gradient, and a conditional Smyth-completeness result under bounded-below potential. Five open questions close the development --- including the failure of closure under the $q$-hyperconvex hull, demonstrated on a two-point obstruction --- none of which affects the positive results of \S\S\ref{sec:irro}--\ref{sec:completeness}; each extends the framework in an orthogonal direction.

\section{Preliminaries}\label{sec:prelim}

We follow the standard conventions of asymmetric topology~\cite{Kunzi2001,Kunzi2009,Cobzas2013}. A quasi-metric on a set $X$ is a map $d \colon X \times X \to [0, \infty)$ with $d(x, x) = 0$ and $d(x, z) \le d(x, y) + d(y, z)$ for all $x, y, z \in X$. It is $T_0$ when $d(x, y) = d(y, x) = 0$ implies $x = y$. The conjugate and symmetrisation are
\[
\dinv(x, y) = d(y, x), \qquad \ds(x, y) = \max\!\left\lbrace d(x, y),\ d(y, x) \right\rbrace.
\]
Under $T_0$, $\ds$ is a metric. The asymmetry
\begin{equation}\label{eq:asym-def}
\asym(x, y) = d(x, y) - d(y, x)
\end{equation}
is antisymmetric in $(x, y)$ and vanishes on the diagonal. We view $\asym$ as a real-valued $1$-cochain on the complete directed graph $K_X$ (the graph with vertex set $X$ and one directed edge for every ordered pair of distinct vertices), i.e.\ as a map on ordered pairs that is antisymmetric under reversal. A \emph{closed loop} in $X$ is a tuple $(x_0, x_1, \ldots, x_n)$ with $x_n = x_0$; the cycle sum $\sum_{i=0}^{n-1} \asym(x_i, x_{i+1})$ is the \emph{coboundary} of $\asym$ along the loop. We say $\asym$ is \emph{exact} when it is the coboundary of some $0$-cochain, i.e.\ when there is a scalar potential $\pot \colon X \to \RR$ with $\asym(x, y) = \pot(y) - \pot(x)$ for all $x, y$. Throughout, a \emph{potential} is a function $\pot \colon X \to \RR$; two potentials are \emph{equivalent} if they differ by an additive constant. A map $\phi \colon (X, d) \to (Y, D)$ between $T_0$-quasi-metric spaces is a \emph{$q$-isometry} when $D(\phi(x), \phi(x')) = d(x, x')$ for all $x, x' \in X$.

The running example in asymmetric topology is the \emph{upper quasi-metric} $u(s, t) = (t - s)^+ = \max\!\left\lbrace t - s,\ 0 \right\rbrace$ on $\RR$, $\ZZ$, $\NN$, or $[0, \infty)$. Its symmetrisation is the Euclidean distance $\ds(s, t) = |s - t|$. The asymmetry is $\asym(s, t) = t - s$, which is $\pot(t) - \pot(s)$ for $\pot(t) = t$. Thus $(\RR, u)$ is irrotational with potential the identity.

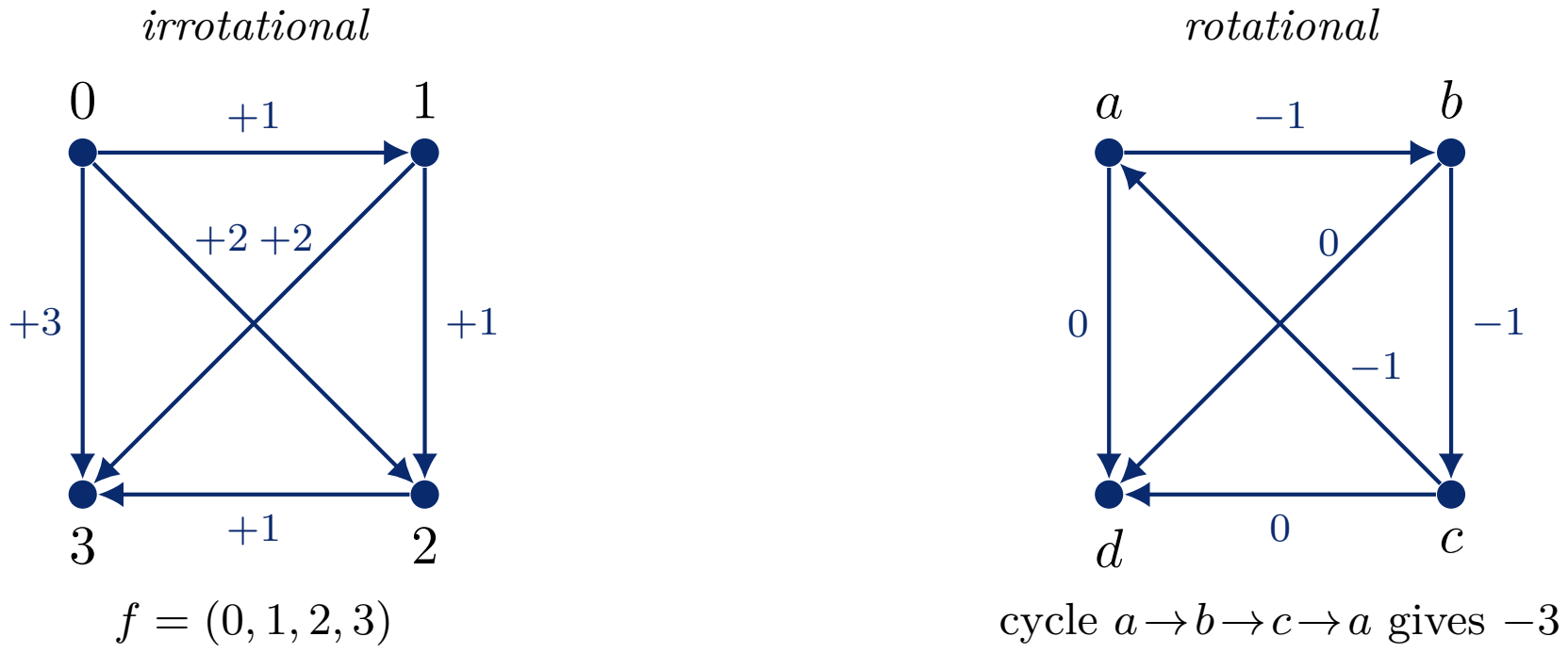
\begin{figure}[ht]
\centering
\begin{tikzpicture}[scale=1.0,
  pt/.style={circle, fill=navy, inner sep=2pt},
  dir/.style={-{Latex[length=1.8mm, width=1.8mm]}, thick, navy},
  lbl/.style={font=\scriptsize},
  vl/.style={font=\footnotesize}]
  \begin{scope}[shift={(-3.6, 0)}]
    \node[pt, label=above:{$0$}] (a) at (-1.2, 1.2) {};
    \node[pt, label=above:{$1$}] (b) at (1.2, 1.2) {};
    \node[pt, label=below:{$2$}] (c) at (1.2, -1.2) {};
    \node[pt, label=below:{$3$}] (d) at (-1.2, -1.2) {};
    \draw[dir] (a) -- node[lbl, above]{$+1$} (b);
    \draw[dir] (b) -- node[lbl, right]{$+1$} (c);
    \draw[dir] (c) -- node[lbl, below]{$+1$} (d);
    \draw[dir] (a) -- node[lbl, left]{$+3$} (d);
    \draw[dir] (a) -- node[lbl, pos=0.3, above right, inner sep=0.5pt]{$+2$} (c);
    \draw[dir] (b) -- node[lbl, pos=0.3, above left, inner sep=0.5pt]{$+2$} (d);
    \node[vl, font=\footnotesize\itshape] at (0, 2.1) {irrotational};
    \node[vl] at (0, -2.1) {$\pot = (0, 1, 2, 3)$};
  \end{scope}
  \begin{scope}[shift={(3.6, 0)}]
    \node[pt, label=above:{$a$}] (a) at (-1.2, 1.2) {};
    \node[pt, label=above:{$b$}] (b) at (1.2, 1.2) {};
    \node[pt, label=below:{$c$}] (c) at (1.2, -1.2) {};
    \node[pt, label=below:{$d$}] (d) at (-1.2, -1.2) {};
    \draw[dir] (a) -- node[lbl, above]{$-1$} (b);
    \draw[dir] (b) -- node[lbl, right]{$-1$} (c);
    \draw[dir] (c) -- node[lbl, pos=0.3, above right, inner sep=0.5pt]{$-1$} (a);
    \draw[dir] (c) -- node[lbl, below]{$0$} (d);
    \draw[dir] (a) -- node[lbl, left]{$0$} (d);
    \draw[dir] (b) -- node[lbl, pos=0.3, above left, inner sep=0.5pt]{$0$} (d);
    \node[vl, font=\footnotesize\itshape] at (0, 2.1) {rotational};
    \node[vl] at (0, -2.1) {cycle $a\!\to\!b\!\to\!c\!\to\!a$ gives $-3$};
  \end{scope}
\end{tikzpicture}
\caption{Oriented $K_X$ on four points, with the asymmetry value $\asym(x, y)$ written on each directed edge $x \to y$ (edges $y \to x$ carry the negated value; only one orientation shown per pair). Left: an irrotational example with potential $\pot(n) = n$ reconstructing every edge via $\asym(x, y) = \pot(y) - \pot(x)$. Right: a rotational example whose embedded cycle $(a, b, c, a)$ sums to $-3$; no scalar potential on four vertices can account for this signed total.}
\label{fig:KX-contrast}
\end{figure}

Figure~\ref{fig:KX-contrast} shows two four-point examples side by side: a small restriction of the upper integers (irrotational) on the left, and a four-point perturbation of the minimal rotational triangle (rotational) on the right. The left panel exhibits a consistent vertex-valued potential $\pot$ from which every oriented edge of $K_X$ can be reconstructed by subtraction. The right panel displays signed edge values that cannot be so reconstructed: no scalar assignment on the four vertices produces the given asymmetry values.

We now recall the $q$-hyperconvex (Isbell) hull in the function-pair model of Kemajou, K\"unzi and Olela Otafudu~\cite{KemajouKunziOtafudu2012}, in the form used by~\cite{KunziOtafudu2012,AgyingiHaihamboKunzi2013}. A pair $\pot = (f_1, f_2)$ of nonnegative functions on $X$ is \emph{ample} when $d(x, y) \le f_2(x) + f_1(y)$ for all $x, y$. Order ample pairs coordinatewise; $Q(X)$ consists of the minimal ample pairs. Minimality is equivalent to the extremality identities
\begin{equation}\label{eq:extremality}
f_1(x) = \sup_{y \in X} \bigl(d(y, x) - f_2(y)\bigr)^+, \qquad f_2(x) = \sup_{y \in X} \bigl(d(x, y) - f_1(y)\bigr)^+.
\end{equation}
The hull quasi-metric is
\begin{equation}\label{eq:hull-metric}
D(f, g) = \max\!\left\lbrace \sup_{x \in X} \bigl(f_1(x) - g_1(x)\bigr)^+,\ \sup_{x \in X} \bigl(g_2(x) - f_2(x)\bigr)^+ \right\rbrace,
\end{equation}
and the canonical embedding is $e(x) = \!\left(d(x, \cdot),\ d(\cdot, x)\right)$, which satisfies $D(e(x), e(y)) = d(x, y)$. Writing $\widehat{\asym}(f, g) = D(f, g) - D(g, f)$ for the asymmetry on $Q(X)$, the question of whether $\widehat{\asym}$ is exact whenever $\asym$ is admits a negative answer in general; see Question~\ref{q:hull-closure} in Section~\ref{sec:open}.

\section{The irrotational condition}\label{sec:irro}

With preliminaries in place, we introduce the main object.

\begin{definition}\label{def:irro}
A $T_0$-quasi-metric space $(X, d)$ is \emph{irrotational} when the asymmetry $1$-cochain $\asym$ vanishes on every closed loop: for every finite tuple $(x_0, x_1, \ldots, x_n)$ with $x_n = x_0$,
\[
\asym(x_0, x_1) + \asym(x_1, x_2) + \cdots + \asym(x_{n-1}, x_n) = 0.
\]
Otherwise $(X, d)$ is \emph{rotational}; the quantity
\[
\mathrm{rot}(x_0, \ldots, x_{n-1}) \ :=\ \sum_{i=0}^{n-1} \asym\!\left(x_i,\ x_{(i+1) \bmod n}\right)
\]
is the \emph{rotation} of the cycle, and takes values in $\RR$.
\end{definition}

Antisymmetry of $\asym$ ensures the rotation is unchanged by cyclic reindexing and reverses sign under loop reversal, so irrotationality is a condition on unoriented cycles. The main structural result is that this cycle condition admits two further equivalent formulations: the existence of a global potential, and a drift-plus-symmetric decomposition of $d$ itself.

\begin{theorem}[Characterisation by potential]\label{thm:potential}
Let $(X, d)$ be a $T_0$-quasi-metric space. The following are equivalent.
\begin{enumerate}
\item[\textup{(a)}] $(X, d)$ is irrotational.
\item[\textup{(b)}] There exists a potential $\pot \colon X \to \RR$ with $\asym(x, y) = \pot(y) - \pot(x)$ for all $x, y \in X$.
\item[\textup{(c)}] There exist $\pot \colon X \to \RR$ and a symmetric $\sym \colon X \times X \to [0, \infty)$ with $\sym(x, x) = 0$ such that
\begin{equation}\label{eq:decomp}
d(x, y) \ =\ \tfrac{1}{2}\!\left(\pot(y) - \pot(x)\right) + \sym(x, y), \qquad x, y \in X.
\end{equation}
\end{enumerate}
When these hold, $\pot$ in \textup{(b)} is unique up to an additive constant and determines $\sym$ in \textup{(c)} by
\begin{equation}\label{eq:sym-formula}
\sym(x, y) \ =\ \tfrac{1}{2}\!\left(d(x, y) + d(y, x)\right).
\end{equation}
\end{theorem}

\begin{proof}
(a) $\Rightarrow$ (b). Fix a basepoint $x_0 \in X$ and define the candidate potential
\[
\pot(x) \ :=\ \asym(x_0, x) \ =\ d(x_0, x) - d(x, x_0), \qquad x \in X.
\]
By construction $\pot(x_0) = \asym(x_0, x_0) = 0$. We verify $\asym(x, y) = \pot(y) - \pot(x)$ for every ordered pair $(x, y) \in X \times X$. The triangle $(x_0, x, y, x_0)$ is a closed loop of length three in $X$, and irrotationality applied to it gives
\[
\asym(x_0, x) + \asym(x, y) + \asym(y, x_0) \ =\ 0.
\]
Antisymmetry of $\asym$ in its two arguments gives $\asym(y, x_0) = -\asym(x_0, y) = -\pot(y)$ (the last equality by the defining formula of $\pot$). Substituting,
\[
\pot(x) + \asym(x, y) - \pot(y) \ =\ 0 \quad\Longleftrightarrow\quad \asym(x, y) \ =\ \pot(y) - \pot(x).
\]
This holds for every $(x, y)$, which is (b).

(b) $\Rightarrow$ (c). Given $\pot$ with $\asym(x, y) = \pot(y) - \pot(x)$, set $\sym(x, y) = \tfrac{1}{2}\!\left(d(x, y) + d(y, x)\right)$. Then $\sym$ is symmetric, nonnegative, and $\sym(x, x) = 0$. We verify \eqref{eq:decomp}:
\[
\begin{aligned}
\tfrac{1}{2}\!\left(\pot(y) - \pot(x)\right) + \sym(x, y)
 &\ =\ \tfrac{1}{2}\,\asym(x, y) + \tfrac{1}{2}\!\left(d(x, y) + d(y, x)\right) \\
 &\ =\ \tfrac{1}{2}\!\left(d(x, y) - d(y, x)\right) + \tfrac{1}{2}\!\left(d(x, y) + d(y, x)\right)
 \ =\ d(x, y).
\end{aligned}
\]

(c) $\Rightarrow$ (a). Given \eqref{eq:decomp}, compute
\[
\asym(x, y) \ =\ d(x, y) - d(y, x) \ =\ \tfrac{1}{2}\!\left(\pot(y) - \pot(x)\right) + \sym(x, y) - \tfrac{1}{2}\!\left(\pot(x) - \pot(y)\right) - \sym(y, x) \ =\ \pot(y) - \pot(x),
\]
since $\sym$ is symmetric. For any closed loop $(x_0, \ldots, x_n = x_0)$,
\[
\sum_{i=0}^{n-1} \asym(x_i, x_{i+1}) \ =\ \sum_{i=0}^{n-1} \!\left(\pot(x_{i+1}) - \pot(x_i)\right) \ =\ \pot(x_n) - \pot(x_0) \ =\ 0,
\]
so $(X, d)$ is irrotational.

Uniqueness of $\pot$ up to an additive constant: if $\pot'$ also satisfies $\asym(x, y) = \pot'(y) - \pot'(x)$, then $(\pot' - \pot)(y) = (\pot' - \pot)(x)$ for all $x, y \in X$, so $\pot' - \pot$ is constant. Formula~\eqref{eq:sym-formula} is forced by the construction in (b) $\Rightarrow$ (c): adding any constant to $\pot$ leaves both $\asym$ and the right-hand side of \eqref{eq:decomp} unchanged, so $\sym$ is determined by $d$ alone.
\end{proof}

\begin{remark}[Cohomological dichotomy]\label{rem:cohom}
Theorem~\ref{thm:potential} is equivalent to the vanishing of a first cohomology class. View $K_X$ as a $1$-dimensional CW complex (vertices and edges only, no $2$-cells) and take cellular cochains with real coefficients: $0$-cochains $C^0 = \RR^X$ and antisymmetric $1$-cochains $C^1 = \{\phi : X \times X \to \RR \mid \phi(x, y) = -\phi(y, x)\}$, with coboundary $\delta: C^0 \to C^1$, $(\delta \pot)(x, y) = \pot(y) - \pot(x)$. There being no $2$-cells, $H^1(K_X, \RR) := C^1 / \operatorname{im}(\delta)$. By standard graph cohomology, a $1$-cochain on $K_n$ is a coboundary iff every closed-cycle sum vanishes, and since every closed cycle in $K_n$ decomposes as a $\ZZ$-combination of triangles, triangle rotations alone detect exactness. With $n := |X|$ (treated finite here for the dimension count; the equivalence of~(a)--(c) holds without finiteness), $\dim C^1 = \binom{n}{2}$, $\dim \operatorname{im}(\delta) = n - 1$ (the kernel is the constants), so $\dim H^1(K_X, \RR) = \binom{n}{2} - (n - 1) = \binom{n - 1}{2}$. Theorem~\ref{thm:potential} therefore reads: $(X, d)$ is irrotational iff $[\asym] = 0$ in $H^1(K_X, \RR)$. The irrotational condition cuts out the low-dimensional subspace $\mathrm{im}(\delta)$ of the $\binom{n}{2}$-dimensional antisymmetric $1$-cochain space $C^1$: this subspace has dimension $n - 1$ (equivalently, codimension $\binom{n - 1}{2}$), so irrotational asymmetries form a thin slice, with the generic $T_0$-quasi-metric belonging to the rotational stratum stratified by the value of $[\asym] \in H^1(K_X, \RR) \cong \RR^{\binom{n-1}{2}}$. The decomposition $C^1 = \mathrm{im}(\delta) \oplus H^1(K_X, \RR)^{\perp}$ is the gradient part of the standard combinatorial Hodge decomposition on $K_X$, viewed as a graph with no $2$-cells~\cite{Lim2020}; the irrotational / rotational dichotomy is the $T_0$-quasi-metric analogue of the gradient-vs-nonzero-harmonic split for edge functions on a graph. This cohomological dichotomy is the invariant-theoretic restatement of the trichotomy~(a)\,$\Leftrightarrow$\,(b)\,$\Leftrightarrow$\,(c) above; it is also the natural starting point for a finer stratification of the rotational stratum, left as an open question in Section~\ref{sec:open}.
\end{remark}

\begin{figure}[htbp]
\centering
\begin{tikzpicture}[
  scale=0.92, transform shape,
  node distance=0mm,
  pt/.style={circle, fill=navy, inner sep=1.9pt},
  axis/.style={-{Latex[length=1.8mm, width=1.8mm]}, semithick, black!55},
  level/.style={densely dotted, black!45, thin},
  deltab/.style={decorate, decoration={brace, amplitude=5pt, raise=1.5pt}, semithick, orange!75!red},
  deltabbelow/.style={decorate, decoration={brace, amplitude=5pt, mirror, raise=1.5pt}, semithick, orange!75!red},
  symbar/.style={line width=10pt, navy!60, line cap=butt},
  driftbar/.style={line width=10pt, orange!75!red, line cap=butt},
  ghostbar/.style={line width=10pt, orange!75!red, dash pattern=on 2.5pt off 1.8pt, line cap=butt, opacity=0.85},
  lbl/.style={font=\footnotesize},
  lbls/.style={font=\scriptsize},
  panel/.style={font=\small\bfseries, navy}]

  \begin{scope}[xshift=0cm, yshift=0cm]
    \draw[axis] (-0.25, 0) -- (6.2, 0) node[right, lbl]{$X$};
    \draw[axis] (0, -0.25) -- (0, 3.6) node[above, lbl]{$\pot$};
    \draw[densely dotted, black!35, thick] plot[smooth, tension=0.5] coordinates
      {(0.25,0.35) (1.2,1.0) (2.1,1.25) (3.1,1.75) (4.5,2.6) (5.6,2.95)};
    \node[pt] (xdot) at (1.2, 1.0) {};
    \node[pt] (ydot) at (4.5, 2.6) {};
    \draw[level] (1.2, 0) -- (xdot);
    \draw[level] (4.5, 0) -- (ydot);
    \node[lbl, below=1pt] at (1.2, 0) {$x$};
    \node[lbl, below=1pt] at (4.5, 0) {$y$};
    \node[lbl, anchor=east] at (1.1, 1.0) {$\pot(x)$};
    \node[lbl, anchor=east] at (4.4, 2.6) {$\pot(y)$};
    \draw[level] (1.2, 1.0) -- (4.5, 1.0);
    \draw[deltab] (4.75, 1.0) -- (4.75, 2.6);
    \node[lbls, orange!70!red, anchor=west] at (4.95, 1.8) {$\Delta = \pot(y) - \pot(x)$};
    \node[panel, anchor=south west] at (-0.2, 3.65) {(a)\ \ potential landscape};
    \node[lbls, black!60, anchor=north west] at (-0.2, -0.45) {abstract points on $X$; heights are the global $\pot: X \to \RR$};
  \end{scope}

  \begin{scope}[xshift=9.8cm, yshift=0cm]
    \draw[axis] (-0.1, 0) -- (6.4, 0);
    \draw[axis] (0, -0.3) -- (0, 3.6);
    \def\symX{3.6}
    \def\halfD{1.0}
    \draw[symbar]   (0.02, 2.65) -- (\symX, 2.65);
    \draw[driftbar] (\symX, 2.65) -- (\symX+\halfD, 2.65);
    \node[lbl, anchor=east] at (-0.15, 2.65) {$d(x, y)$};
    \node[lbls, white, font=\scriptsize\bfseries] at ({\symX/2}, 2.65) {$\sym(x, y)$};
    \node[lbls, white, font=\scriptsize\bfseries] at ({\symX+\halfD/2}, 2.65) {$+\tfrac{1}{2}\Delta$};
    \draw[symbar]   (0.02, 1.25) -- (\symX-\halfD, 1.25);
    \draw[ghostbar] (\symX-\halfD, 1.25) -- (\symX, 1.25);
    \node[lbl, anchor=east] at (-0.15, 1.25) {$d(y, x)$};
    \node[lbls, white, font=\scriptsize\bfseries] at ({(\symX-\halfD)/2}, 1.25) {$\sym - \tfrac{1}{2}\Delta$};
    \node[lbls, orange!70!red, font=\scriptsize] at ({\symX-\halfD/2}, 1.65) {$-\tfrac{1}{2}\Delta$ (missing)};
    \draw[densely dashed, black!40] (\symX, 0.3) -- (\symX, 3.3);
    \node[lbls, black!60, anchor=south] at (\symX, 3.3) {baseline $\sym(x, y)$};
    \draw[deltabbelow] (\symX-\halfD, 0.65) -- (\symX+\halfD, 0.65);
    \node[lbls, orange!70!red, anchor=north, align=center] at (\symX, 0.3)
      {$d(x, y) - d(y, x) = \Delta$ \\ $=\ \pot(y) - \pot(x)\ =\ \asym(x, y)$};
    \node[panel, anchor=south west] at (-0.2, 3.65) {(b)\ \ decomposition $d = \sym + \tfrac{1}{2}\Delta$};
  \end{scope}
\end{tikzpicture}
\caption{The irrotational decomposition $d(x, y) = \sym(x, y) + \tfrac{1}{2}(\pot(y) - \pot(x))$ visualised. \textbf{Panel (a)} shows the potential $\pot: X \to \RR$ as an abstract real-valued function on $X$; the height difference $\Delta := \pot(y) - \pot(x)$ is the quantity irrotationality forces to exist globally (Theorem~\ref{thm:potential}). \textbf{Panel (b)} decomposes the two directed distances as horizontal bars sharing a common \emph{symmetric baseline} $\sym(x, y) = \tfrac{1}{2}(d(x, y) + d(y, x))$, with signed half-drifts $\pm \tfrac{1}{2}\Delta$: the forward distance $d(x, y)$ \emph{extends} past the baseline by $+\tfrac{1}{2}\Delta$ (solid orange), the backward distance $d(y, x)$ \emph{falls short} by $-\tfrac{1}{2}\Delta$ (dashed-orange ghost). The two bar tips therefore differ by exactly $\Delta$, which equals both $\asym(x, y)$ and $\pot(y) - \pot(x)$. Rotational spaces admit no such consistent $\pot$: a globally defined height assignment of this form exists if and only if every triangle rotation $\mathrm{rot}(x, y, z)$ vanishes.}
\label{fig:drift}
\end{figure}
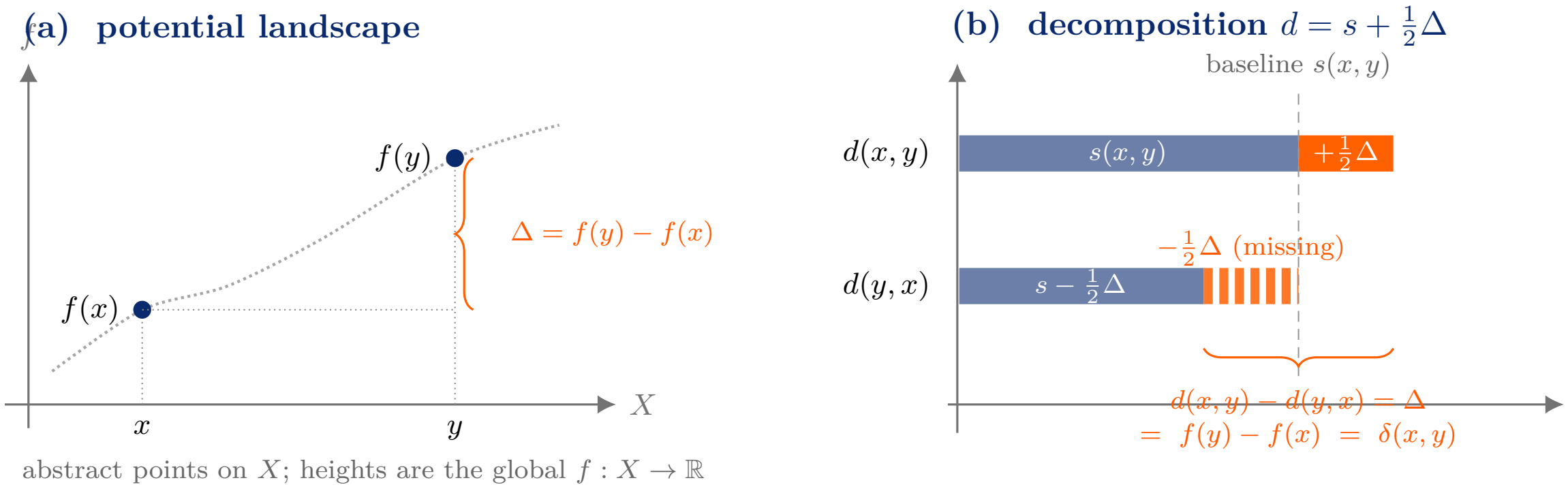

The characterisation reduces an infinite family of cycle equalities to a single-parameter potential $\pot$, and it decomposes an irrotational quasi-metric into its purely symmetric part $\sym = \tfrac{1}{2}\!\left(d + \dinv\right)$ and a drift $\tfrac{1}{2}(\pot(y) - \pot(x))$. It will be convenient to record the conjugate-symmetric form
\begin{equation}\label{eq:decomp-forward-backward}
d(x, y) \ =\ \sym(x, y) + \tfrac{1}{2}\!\left(\pot(y) - \pot(x)\right), \qquad d(y, x) \ =\ \sym(x, y) + \tfrac{1}{2}\!\left(\pot(x) - \pot(y)\right),
\end{equation}
which makes visible that $\sym$ carries the symmetric content and the signed potential difference carries the drift. Figure~\ref{fig:drift} visualises this split: the distance $d(x, y)$ reads as a baseline symmetric cost $\sym(x, y)$ plus a signed drift $\tfrac{1}{2}(\pot(y) - \pot(x))$ whose sign tracks the height difference of $\pot$ between endpoints.

For a given potential $\pot$, not every nonnegative symmetric $\sym$ yields a valid $T_0$-quasi-metric via \eqref{eq:decomp}; the three necessary compatibility conditions are recorded next.

\begin{proposition}[Constraints on $\sym$]\label{prop:constraints}
Let $\pot \colon X \to \RR$ and let $\sym \colon X \times X \to [0, \infty)$ be symmetric with $\sym(x, x) = 0$. Define $d$ by \eqref{eq:decomp}. Then $d$ is a $T_0$-quasi-metric on $X$ if and only if:
\begin{enumerate}
\item[\textup{(i)}] (Nonnegativity.) $\sym(x, y) \ge \tfrac{1}{2}|\pot(y) - \pot(x)|$ for all $x, y \in X$.
\item[\textup{(ii)}] (Triangle inequality.) For all $x, y, z \in X$, $\sym(x, z) \le \sym(x, y) + \sym(y, z)$.
\item[\textup{(iii)}] ($T_0$.) For $x \ne y$, $\sym(x, y) > 0$; this is automatic whenever $\pot(x) \ne \pot(y)$ via (i) (which forces $\sym(x, y) \ge \tfrac{1}{2}|\pot(x) - \pot(y)| > 0$), and must be imposed separately on pairs with $\pot(x) = \pot(y)$.
\end{enumerate}
In particular, $\sym$ is a pseudometric on $X$ and becomes a metric exactly when (iii) holds; equivalently, $(X, \sym)$ is a metric iff $d$ is $T_0$.
\end{proposition}

\begin{proof}
\emph{Nonnegativity (i).} The two directed distances in \eqref{eq:decomp-forward-backward} read
\[
d(x, y) \ =\ \sym(x, y) + \tfrac{1}{2}\!\left(\pot(y) - \pot(x)\right), \qquad d(y, x) \ =\ \sym(x, y) + \tfrac{1}{2}\!\left(\pot(x) - \pot(y)\right).
\]
Both must be $\ge 0$ for $d$ to map into $[0, \infty)$, giving $\sym(x, y) \ge \tfrac{1}{2}(\pot(x) - \pot(y))$ (from $d(y, x) \ge 0$) and $\sym(x, y) \ge \tfrac{1}{2}(\pot(y) - \pot(x))$ (from $d(x, y) \ge 0$). These two inequalities combine to $\sym(x, y) \ge \max\!\left\lbrace \tfrac{1}{2}(\pot(x) - \pot(y)),\ \tfrac{1}{2}(\pot(y) - \pot(x)) \right\rbrace = \tfrac{1}{2}|\pot(y) - \pot(x)|$.

Conversely, if $\sym(x, y) \ge \tfrac{1}{2}|\pot(y) - \pot(x)|$, both $d(x, y)$ and $d(y, x)$ as defined by \eqref{eq:decomp} are nonnegative, reversing the deduction. Hence (i) is equivalent to $d$ taking values in $[0, \infty)$.

\emph{Triangle inequality (ii).} The triangle inequality for $d$ reads $d(x, z) \le d(x, y) + d(y, z)$ for every $x, y, z \in X$. Expanding each distance via \eqref{eq:decomp},
\begin{align*}
d(x, z)
 &\ =\ \tfrac{1}{2}\!\left(\pot(z) - \pot(x)\right) + \sym(x, z), \\
d(x, y) + d(y, z)
 &\ =\ \tfrac{1}{2}\!\left(\pot(y) - \pot(x)\right) + \sym(x, y) + \tfrac{1}{2}\!\left(\pot(z) - \pot(y)\right) + \sym(y, z) \\
 &\ =\ \tfrac{1}{2}\!\left(\pot(z) - \pot(x)\right) + \sym(x, y) + \sym(y, z),
\end{align*}
where the potential-difference terms $\tfrac{1}{2}(\pot(y) - \pot(x)) + \tfrac{1}{2}(\pot(z) - \pot(y))$ telescope to $\tfrac{1}{2}(\pot(z) - \pot(x))$. Subtracting the common $\tfrac{1}{2}(\pot(z) - \pot(x))$ from both sides leaves $\sym(x, z) \le \sym(x, y) + \sym(y, z)$, which is exactly the triangle inequality for $\sym$. Symmetry of $\sym$ makes this inequality self-dual: the dual triangle inequality $d(z, x) \le d(z, y) + d(y, x)$ expands to the same symmetric-side condition after telescoping, so a single triangle condition on $\sym$ captures both directed triangle inequalities on $d$.

\emph{$T_0$ (iii).} The $T_0$ axiom for $d$ states: $x \ne y$ implies $d(x, y) + d(y, x) > 0$, equivalently $\max(d(x, y), d(y, x)) > 0$. By \eqref{eq:decomp-forward-backward},
\[
d(x, y) + d(y, x) \ =\ 2\sym(x, y),
\]
since the drift terms $\tfrac{1}{2}(\pot(y) - \pot(x))$ and $\tfrac{1}{2}(\pot(x) - \pot(y))$ cancel. So $d(x, y) + d(y, x) > 0 \iff \sym(x, y) > 0$. If $\sym(x, y) > 0$ at $x \ne y$ we are done. If $\sym(x, y) = 0$, then by (i) we need $\pot(x) = \pot(y)$ (equivalently, $|\pot(y) - \pot(x)| = 0$), and then $d(x, y) = d(y, x) = 0$, violating $T_0$ at $(x, y)$. The only way to maintain $T_0$ when $\sym(x, y) = 0$ is to prevent this case, i.e.\ to impose $\sym(x, y) > 0$ whenever $x \ne y$ (and $\pot(x) = \pot(y)$ with $\sym$ bounded below by $\tfrac{1}{2}|\pot(x) - \pot(y)| = 0$). The three cases in (iii) — $\sym(x, y) > 0$, or $\pot(x) \ne \pot(y)$ with $\sym(x, y) = \tfrac{1}{2}|\pot(x) - \pot(y)| > 0$ — exhaust the ways to satisfy $T_0$ while respecting (i).
\end{proof}

Condition (ii) shows $\sym$ is a pseudometric regardless of $\pot$. The nonnegativity gap in (i) ties the two components: a steep potential forces a large symmetric floor. In the extreme case where $\sym(x, y) = \tfrac{1}{2}|\pot(y) - \pot(x)|$ for every pair, one of $d(x, y)$ or $d(y, x)$ vanishes and the other equals $|\pot(y) - \pot(x)|$; this is the upper quasi-metric case $u \circ \pot$, pulled back along the potential.

The irrotational class interfaces cleanly with the classical notion of weightability, of which it is a direct generalisation.

\begin{proposition}[Weightable $\Rightarrow$ irrotational]\label{prop:weightable}
Every weightable $T_0$-quasi-metric is irrotational. If $w \colon X \to [0, \infty)$ is a weight for $d$, in the sense that
\begin{equation}\label{eq:weightable}
d(x, y) + w(x) \ =\ d(y, x) + w(y) \qquad \text{for all } x, y \in X,
\end{equation}
then $\pot := w$ is a potential for $d$ and $\sym(x, y) = \tfrac{1}{2}\!\left(d(x, y) + d(y, x)\right)$. Conversely, an irrotational $T_0$-quasi-metric with potential $\pot$ is weightable iff $\pot$ is bounded below on $X$; in that case $w := \pot + c$ with $c := -\inf_X \pot$ is a weight.
\end{proposition}

\begin{proof}
\emph{Weightable $\Rightarrow$ irrotational.} Rearranging the defining identity \eqref{eq:weightable} to isolate the asymmetry:
\[
d(x, y) - d(y, x) \ =\ w(y) - w(x),
\]
i.e.\ $\asym(x, y) = w(y) - w(x)$. Setting $\pot := w$ gives $\asym(x, y) = \pot(y) - \pot(x)$, which is (b) of Theorem~\ref{thm:potential}. Theorem~\ref{thm:potential}(a) then gives irrotationality, and the uniqueness-up-to-constant clause of Theorem~\ref{thm:potential} forces $\sym$ in the decomposition \eqref{eq:decomp} to equal $\tfrac{1}{2}(d(x, y) + d(y, x))$ via formula \eqref{eq:sym-formula}.

\emph{Irrotational $+$ bounded-below $\pot$ $\Rightarrow$ weightable.} Suppose $(X, d)$ is irrotational with potential $\pot$, and that $\pot$ is bounded below: $\inf_X \pot =: -c > -\infty$. Set $w := \pot + c$. By construction $w(x) = \pot(x) - \inf_X \pot \ge 0$ for every $x \in X$, so $w \colon X \to [0, \infty)$. Verify \eqref{eq:weightable}:
\[
d(x, y) + w(x) - d(y, x) - w(y) \ =\ \asym(x, y) + w(x) - w(y) \ =\ \asym(x, y) + \pot(x) - \pot(y).
\]
By irrotationality, $\asym(x, y) = \pot(y) - \pot(x)$, so the expression equals $\pot(y) - \pot(x) + \pot(x) - \pot(y) = 0$. Hence $d(x, y) + w(x) = d(y, x) + w(y)$ for every $x, y$, and $w$ is a weight.

\emph{Weightable $\Rightarrow$ bounded-below $\pot$.} If a weight $w \ge 0$ exists, comparing $\asym(x, y) = \pot(y) - \pot(x)$ (from irrotationality) with $\asym(x, y) = w(y) - w(x)$ (from weightability) gives $(w - \pot)(y) = (w - \pot)(x)$ for every $x, y$, so $w - \pot = c$ is a real constant. The constraint $w \ge 0$ reads $\pot + c \ge 0$, i.e.\ $c \ge -\pot(x)$ for every $x$, equivalently $c \ge -\inf_X \pot$. For this to be achievable we need $-\inf_X \pot < \infty$, i.e.\ $\inf_X \pot > -\infty$: $\pot$ is bounded below. The minimal such choice is $c = -\inf_X \pot$, giving $w = \pot - \inf_X \pot$.
\end{proof}

The irrotational condition is strictly weaker than weightability: it drops the sign constraint on the potential, allowing drifts unbounded in either direction. A bounded irrotational space admits an additive shift that recovers a weight; a space with unbounded-below potential such as $(\ZZ, u)$, where $\pot(n) = n$ has no lower bound, is irrotational without being weightable. Dropping the sign constraint is precisely what Castellano, Giordano Bruno, and Zava~\cite{CastellanoGiordanoBrunoZava2023} proposed under the name \emph{weakly weighted} quasi-metric; condition (b) of Theorem~\ref{thm:potential} reproduces their definition, so the class of irrotational $T_0$-quasi-metrics coincides with the class of $T_0$-weakly-weighted ones. The converse direction of Proposition~\ref{prop:weightable} coincides with~\cite[Prop.~2.7(a)]{CastellanoGiordanoBrunoZava2023} and is reproduced here for self-containedness with the present potential notation.

\begin{remark}[Scope of the contribution relative to \cite{CastellanoGiordanoBrunoZava2023}]\label{rem:cgbz-delta}
To situate the contribution precisely against the weakly-weighted framework: the equivalence (a)$\Leftrightarrow$(b) of Theorem~\ref{thm:potential} is the definition of weakly weighted in cohomological language, and (b)$\Leftrightarrow$(c) is an algebraic rearrangement; the forward direction of Proposition~\ref{prop:weightable} is the Künzi--Vajner~\cite{KunziVajner1994} observation, and the converse coincides with~\cite[Prop.~2.7(a)]{CastellanoGiordanoBrunoZava2023}. The contributions of the present paper are: the cycle-sum / cohomological reading (equation~\eqref{eq:cycle-sum}, Remark~\ref{rem:cohom}); the drift-plus-symmetric decomposition as a definitional vehicle (Theorem~\ref{thm:potential}(c), Proposition~\ref{prop:constraints}); closure under sum products (Theorem~\ref{thm:sum-product}) --- a different operation from the categorical coproduct (disjoint union) treated in~\cite[Cor.~2.15]{CastellanoGiordanoBrunoZava2023}; the coordinate-coherence characterisation of max-product closure (Theorem~\ref{thm:max-product}); the finite-set signed-sum identity (Theorem~\ref{thm:penchant-identity}); the conditional Smyth-completeness result (Proposition~\ref{prop:smyth-bounded}); and, at the level of open problems, the two-point obstruction to irrotational closure under the $q$-hyperconvex hull (Question~\ref{q:hull-closure}), a question not addressed in~\cite{CastellanoGiordanoBrunoZava2023} or in Zava's hull-stability preprint~\cite{Zava2022}.
\end{remark}

\section{Examples and the rotational obstruction}\label{sec:examples}

The irrotational condition admits clean verification on the canonical asymmetric examples, and the simplest rotational obstruction is small enough to display in full.

\begin{example}[Upper integers and upper line]\label{ex:upper}
On $X = \NN$, $\ZZ$, or $\RR$ with $u(s, t) = (t - s)^+$, the asymmetry is $\asym(s, t) = t - s$. The potential is $\pot(t) = t$ (unique up to an additive constant), and $\sym(s, t) = \tfrac{1}{2}|s - t|$. The decomposition~\eqref{eq:decomp} then reads
\[
u(s, t) \ =\ \tfrac{1}{2}(t - s) + \tfrac{1}{2}|t - s|,
\]
which evaluates to $(t - s)^+$. Any cycle $(t_0, t_1, \ldots, t_n = t_0)$ gives $\sum (t_{i+1} - t_i) = 0$ by telescoping, so $(\NN, u)$, $(\ZZ, u)$, and $(\RR, u)$ are all irrotational.
\end{example}

\begin{example}[Sierpi\'nski pair]\label{ex:sierpinski}
Let $S = \{0, 1\}$ with $v(0, 1) = 0$, $v(1, 0) = 1$. Then $\asym(0, 1) = v(0, 1) - v(1, 0) = -1$ and $\asym(1, 0) = 1$. Setting $\pot(0) = 0$ at the basepoint, $\pot(1) = \asym(0, 1) + \pot(0) = -1$; up to an additive shift the balanced choice is $\pot(0) = \tfrac{1}{2}$, $\pot(1) = -\tfrac{1}{2}$, and the symmetric part is $\sym(0, 1) = \tfrac{1}{2}(v(0, 1) + v(1, 0)) = \tfrac{1}{2}$. The only nontrivial cycle $(0, 1, 0)$ gives $\asym(0, 1) + \asym(1, 0) = 0$, so the Sierpi\'nski pair is irrotational.
\end{example}

The next example is the first place where the product of two irrotational factors can fail to be irrotational. The max-coordinate quasi-metric on a four-vertex rectangle, a natural candidate for a two-dimensional extension of the upper line, already contains a rotational triangle.

\begin{example}[Max-coordinate rectangle is rotational]\label{ex:max-rect}
Let $a, b > 0$ and
\[
X \ =\ \left\lbrace (0, 0),\ (a, 0),\ (0, b),\ (a, b) \right\rbrace, \qquad u_2(p, q) \ :=\ \max\!\left\lbrace (q_1 - p_1)^+,\ (q_2 - p_2)^+ \right\rbrace,
\]
the max-coordinate quasi-metric on the rectangle. Consider the triangle $(0, 0) \to (a, 0) \to (a, b) \to (0, 0)$. The forward distances are
\[
u_2\!\left((0, 0), (a, 0)\right) = a, \quad u_2\!\left((a, 0), (a, b)\right) = b, \quad u_2\!\left((a, b), (0, 0)\right) = 0,
\]
with forward sum $a + b$. The backward distances are
\[
u_2\!\left((a, 0), (0, 0)\right) = 0, \quad u_2\!\left((a, b), (a, 0)\right) = 0, \quad u_2\!\left((0, 0), (a, b)\right) = \max\!\left\lbrace a, b \right\rbrace,
\]
with backward sum $\max\!\left\lbrace a, b\right\rbrace$. The cycle rotation is therefore
\[
\mathrm{rot}\!\left((0, 0), (a, 0), (a, b)\right) \ =\ (a + b) - \max\!\left\lbrace a, b\right\rbrace \ =\ \min\!\left\lbrace a, b\right\rbrace \ >\ 0.
\]
Hence $(X, u_2)$ is rotational whenever $\min\!\left\lbrace a, b\right\rbrace > 0$, with rotation $\min\!\left\lbrace a, b\right\rbrace$ on this triangle. By Theorem~\ref{thm:potential} no global potential exists on $(X, u_2)$, even though the outer four-cycle $(0, 0) \to (a, 0) \to (a, b) \to (0, b) \to (0, 0)$ has signed sum zero: by the axis-parallel symmetry of the rectangle, the two forward-max contributions on opposite edges cancel the two backward-max contributions on the opposite pair.
\end{example}

The failure in Example~\ref{ex:max-rect} is structural. The max operation does not distribute over the asymmetry: the piecewise form of $\max\!\left\lbrace d_X, d_Y\right\rbrace(p, q) - \max\!\left\lbrace d_X, d_Y\right\rbrace(q, p)$ depends on which coordinate dominates in each direction, and these dominations need not agree. The sum-coordinate product avoids this.

\begin{example}[Sum-coordinate rectangle is irrotational]\label{ex:sum-rect}
On the same four-vertex set $X$ as in Example~\ref{ex:max-rect}, replace $u_2$ by the sum-coordinate quasi-metric
\[
u_2^+(p, q) \ :=\ (q_1 - p_1)^+ + (q_2 - p_2)^+.
\]
By the identity $(z)^+ - (-z)^+ = z$ applied coordinatewise,
\[
u_2^+(p, q) - u_2^+(q, p) \ =\ (q_1 - p_1) + (q_2 - p_2) \ =\ \pot(q) - \pot(p) \qquad \text{for } \pot(p) := p_1 + p_2.
\]
The potential $\pot(p) = p_1 + p_2$ yields $\sym(p, q) = \tfrac{1}{2}\!\left(|q_1 - p_1| + |q_2 - p_2|\right)$, and every cycle sum vanishes by telescoping. Exhaustive enumeration over the four vertices on the concrete rectangles $(a, b) = (1, 2)$ and $(a, b) = (3, 5)$ confirms the potential solves exactly in each case.
\end{example}

The contrast between Examples~\ref{ex:max-rect} and~\ref{ex:sum-rect} signals that product closure of irrotationality depends on the combining operation: additive products preserve it, maximum products generally do not. Section~\ref{sec:products} develops this systematically.

We now exhibit the minimal rotational obstruction. Three points and distances in $\{1, 2\}$ suffice to produce a nonvanishing cycle, and no smaller counterexample exists since any two-point $T_0$-quasi-metric has a unique nontrivial cycle $(x, y, x)$ whose rotation $\asym(x, y) + \asym(y, x) = 0$ by antisymmetry.

\begin{example}[Minimal rotational triangle]\label{ex:rotational}
Let $X = \{a, b, c\}$ and define the distance matrix
\[
\bigl(d(x, y)\bigr)_{x, y \in \{a, b, c\}} \ =\
\begin{pmatrix}
0 & 1 & 2 \\
2 & 0 & 1 \\
1 & 2 & 0
\end{pmatrix}
\]
with the convention that row-$x$, column-$y$ entry is $d(x, y)$. Explicitly, $d(a, b) = d(b, c) = d(c, a) = 1$ and $d(b, a) = d(c, b) = d(a, c) = 2$.

We first verify $d$ is a $T_0$-quasi-metric. The six directed triangle inequalities are:
\begin{align*}
d(a, c) \ =\ 2 \ &=\ d(a, b) + d(b, c) \ =\ 1 + 1, \\
d(b, a) \ =\ 2 \ &=\ d(b, c) + d(c, a) \ =\ 1 + 1, \\
d(c, b) \ =\ 2 \ &=\ d(c, a) + d(a, b) \ =\ 1 + 1, \\
d(a, b) \ =\ 1 \ &\le\ d(a, c) + d(c, b) \ =\ 2 + 2, \\
d(b, c) \ =\ 1 \ &\le\ d(b, a) + d(a, c) \ =\ 2 + 2, \\
d(c, a) \ =\ 1 \ &\le\ d(c, b) + d(b, a) \ =\ 2 + 2.
\end{align*}
Three of the six are tight; the remaining three have slack $3$. These tight equalities on the ``short'' sides are the structural reason the example sits at the boundary of the rotational stratum. The $T_0$ axiom holds since every ordered pair of distinct points carries a positive distance.

The asymmetry 1-cochain is
\[
\asym(a, b) = -1, \quad \asym(b, c) = -1, \quad \asym(c, a) = -1,
\]
and antisymmetrically $\asym(b, a) = \asym(c, b) = \asym(a, c) = 1$. The cycle $(a, b, c, a)$ has forward sum $d(a, b) + d(b, c) + d(c, a) = 3$ and backward sum $d(a, c) + d(c, b) + d(b, a) = 6$, so
\[
\mathrm{rot}(a, b, c) \ =\ 3 - 6 \ =\ -3 \ \ne\ 0.
\]
The space $(X, d)$ is therefore rotational.

To confirm no potential exists, suppose for contradiction that $\pot$ solves $\asym(x, y) = \pot(y) - \pot(x)$ on $X$. Summing around the cycle gives $\mathrm{rot}(a, b, c) = \pot(b) - \pot(a) + \pot(c) - \pot(b) + \pot(a) - \pot(c) = 0$, contradicting the computed value $-3$.
\end{example}

\begin{figure}[ht]
\centering
\begin{tikzpicture}[scale=1.1,
  pt/.style={circle, fill=navy, inner sep=1.7pt},
  dir/.style={-{Latex[length=2mm, width=2mm]}, thick, navy},
  lbl/.style={font=\footnotesize},
  vl/.style={font=\footnotesize}]
  \begin{scope}[shift={(-3.6, 0)}]
    \node[pt, label=above:{$a$}] (a) at (0, 1.5) {};
    \node[pt, label=below left:{$b$}] (b) at (-1.3, -0.75) {};
    \node[pt, label=below right:{$c$}] (c) at (1.3, -0.75) {};
    \draw[dir] (a) -- node[lbl, left]{$-1$} (b);
    \draw[dir] (b) -- node[lbl, below]{$-1$} (c);
    \draw[dir] (c) -- node[lbl, right]{$-1$} (a);
    \node[vl] at (0, -1.9) {$\mathrm{rot}(a,b,c) = -3$};
    \node[vl, font=\footnotesize\itshape] at (0, 2.3) {rotational};
  \end{scope}
  \begin{scope}[shift={(3.6, 0)}]
    \node[pt, label=above:{$0$}] (p) at (0, 1.5) {};
    \node[pt, label=below left:{$1$}] (q) at (-1.3, -0.75) {};
    \node[pt, label=below right:{$2$}] (r) at (1.3, -0.75) {};
    \draw[dir] (p) -- node[lbl, left]{$+1$} (q);
    \draw[dir] (q) -- node[lbl, below]{$+1$} (r);
    \draw[dir] (r) -- node[lbl, right]{$-2$} (p);
    \node[vl] at (0, -1.9) {$\mathrm{rot}(0,1,2) = 0$};
    \node[vl, font=\footnotesize\itshape] at (0, 2.3) {irrotational};
  \end{scope}
\end{tikzpicture}
\caption{The minimal rotational triangle (left; distances as in Example~\ref{ex:rotational}) and an irrotational three-point witness drawn from the upper integers $(\ZZ, u)$ with potential $\pot(n) = n$ (right). Oriented edges carry asymmetry values $\asym$; irrotationality shows up as the three signed edge values summing to zero around the cycle.}
\label{fig:witness}
\end{figure}
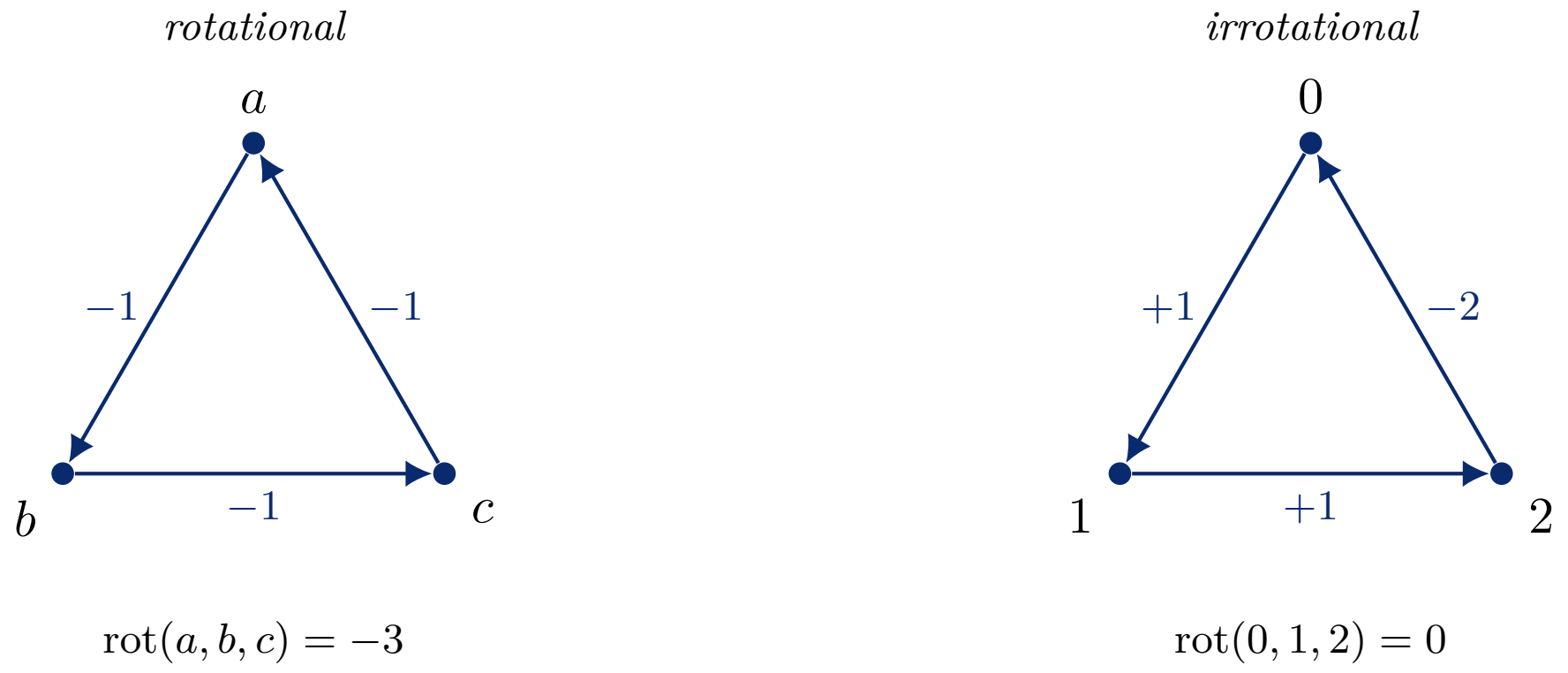

Figure~\ref{fig:witness} displays the rotational triangle side by side with an irrotational three-point example drawn from $u$ on $\ZZ$. The oriented edges carry the asymmetry values; irrotationality is visible as the signed values integrating consistently around the cycle.

\section{Closure under products}\label{sec:products}

A structural condition on $T_0$-quasi-metric spaces should be stable under the natural product operations. For the irrotational class, closure holds unconditionally under additive products and is coordinate-dependent under max products. Let $(X, d_X)$ and $(Y, d_Y)$ be $T_0$-quasi-metric spaces. The \emph{sum product} is
\[
d_X \oplus d_Y\!\left((x, y), (x', y')\right) \ :=\ d_X(x, x') + d_Y(y, y'),
\]
and the \emph{max product} is
\[
d_X \vee d_Y\!\left((x, y), (x', y')\right) \ :=\ \max\!\left\lbrace d_X(x, x'),\ d_Y(y, y') \right\rbrace.
\]
Both are $T_0$-quasi-metrics on $X \times Y$.

\begin{theorem}[Closure under sum products]\label{thm:sum-product}
$(X \times Y, d_X \oplus d_Y)$ is irrotational iff both $(X, d_X)$ and $(Y, d_Y)$ are irrotational. When so, a potential is $\pot_{X \times Y}(x, y) = \pot_X(x) + \pot_Y(y)$ and the symmetric part is $\sym_{X \times Y}\!\left((x, y), (x', y')\right) = \sym_X(x, x') + \sym_Y(y, y')$.
\end{theorem}

\begin{proof}
($\Leftarrow$) Suppose both factors are irrotational, with potentials $\pot_X, \pot_Y$ and symmetric parts $\sym_X, \sym_Y$. Set $\pot_{X \times Y}((x, y)) := \pot_X(x) + \pot_Y(y)$ and $\sym_{X \times Y}((x, y), (x', y')) := \sym_X(x, x') + \sym_Y(y, y')$ as stated. Both $\pot_{X \times Y}$ and $\sym_{X \times Y}$ are well-defined on $X \times Y$ (resp.\ on pairs of points of $X \times Y$), and $\sym_{X \times Y}$ is symmetric and vanishes on the diagonal since both $\sym_X$ and $\sym_Y$ do. Decompose each factor via Theorem~\ref{thm:potential}(c):
\[
d_X(x, x') \ =\ \tfrac{1}{2}\!\left(\pot_X(x') - \pot_X(x)\right) + \sym_X(x, x'), \qquad d_Y(y, y') \ =\ \tfrac{1}{2}\!\left(\pot_Y(y') - \pot_Y(y)\right) + \sym_Y(y, y').
\]
Adding,
\begin{align*}
d_X(x, x') + d_Y(y, y')
 &\ =\ \tfrac{1}{2}\!\left((\pot_X(x') + \pot_Y(y')) - (\pot_X(x) + \pot_Y(y))\right) + \sym_X(x, x') + \sym_Y(y, y') \\
 &\ =\ \tfrac{1}{2}\!\left(\pot_{X \times Y}(x', y') - \pot_{X \times Y}(x, y)\right) + \sym_{X \times Y}((x, y), (x', y')).
\end{align*}
The left-hand side is $(d_X \oplus d_Y)((x, y), (x', y'))$ by definition of the sum product. This is the decomposition \eqref{eq:decomp} for $(X \times Y, d_X \oplus d_Y)$ with the stated potential and symmetric part, so Theorem~\ref{thm:potential}(c) $\Rightarrow$ (a) gives $(X \times Y, d_X \oplus d_Y)$ irrotational.

($\Rightarrow$) Suppose $(X \times Y, d_X \oplus d_Y)$ is irrotational with some potential $\pot_{X \times Y}$. Fix an arbitrary basepoint $y_0 \in Y$ and consider the slice $S := X \times \{y_0\}$. The restriction of $d_X \oplus d_Y$ to $S$ satisfies
\[
(d_X \oplus d_Y)((x, y_0), (x', y_0)) \ =\ d_X(x, x') + d_Y(y_0, y_0) \ =\ d_X(x, x')
\]
since $d_Y(y_0, y_0) = 0$. The slice map $\iota_Y \colon x \mapsto (x, y_0)$ is therefore a $q$-isometry $(X, d_X) \to (S, (d_X \oplus d_Y)|_S)$. Define $\pot_X^\circ(x) := \pot_{X \times Y}(x, y_0)$. For arbitrary $x, x' \in X$,
\[
\asym_X(x, x') \ =\ d_X(x, x') - d_X(x', x) \ =\ (d_X \oplus d_Y)((x, y_0), (x', y_0)) - (d_X \oplus d_Y)((x', y_0), (x, y_0)),
\]
which is $\asym_{X \times Y}((x, y_0), (x', y_0))$ on the slice. By irrotationality of $(X \times Y, d_X \oplus d_Y)$ with potential $\pot_{X \times Y}$,
\[
\asym_{X \times Y}((x, y_0), (x', y_0)) \ =\ \pot_{X \times Y}(x', y_0) - \pot_{X \times Y}(x, y_0) \ =\ \pot_X^\circ(x') - \pot_X^\circ(x).
\]
Combining, $\asym_X(x, x') = \pot_X^\circ(x') - \pot_X^\circ(x)$ for every $(x, x') \in X \times X$, which is condition (b) of Theorem~\ref{thm:potential} for $(X, d_X)$. Hence $(X, d_X)$ is irrotational. The argument is symmetric in $X$ and $Y$ (fix a basepoint $x_0 \in X$ and consider the slice $\{x_0\} \times Y$), so $(Y, d_Y)$ is also irrotational.
\end{proof}

\begin{theorem}[Max products]\label{thm:max-product}
Let $(X, d_X)$ and $(Y, d_Y)$ be irrotational $T_0$-quasi-metric spaces. If one coordinate uniformly dominates --- that is, if there is a choice $c \in \{X, Y\}$ such that the maximum in $(d_X \vee d_Y)((x,y), (x', y'))$ is realised in the $c$-coordinate for every ordered pair --- then the max product $(X \times Y, d_X \vee d_Y)$ is irrotational, with potential $\pot_{X \times Y}((x, y)) = \pot_c(c\text{-coordinate})$. Conversely, when the \emph{coordinate-coherence} condition --- $d_X(x, x') \ge d_Y(y, y')$ iff $d_X(x', x) \ge d_Y(y', y)$ at every ordered pair --- fails on even one pair, the max product may be rotational even with irrotational factors.
\end{theorem}

\begin{proof}
The asymmetry on the max product reads
\begin{equation}\label{eq:max-asym}
\asym_{\vee}\!\left((x, y), (x', y')\right) \ =\ \max\!\left\lbrace d_X(x, x'),\ d_Y(y, y')\right\rbrace - \max\!\left\lbrace d_X(x', x),\ d_Y(y', y)\right\rbrace.
\end{equation}

\emph{Sufficiency (uniform dominance $\Rightarrow$ irrotationality).} Suppose the $X$-coordinate dominates uniformly: for every ordered pair $((x, y), (x', y'))$, $d_X(x, x') \ge d_Y(y, y')$ and $d_X(x', x) \ge d_Y(y', y)$. Then the forward maximum in~\eqref{eq:max-asym} is $d_X(x, x')$ and the backward is $d_X(x', x)$, so
\[
\asym_{\vee}\!\left((x, y), (x', y')\right) \ =\ d_X(x, x') - d_X(x', x) \ =\ \asym_X(x, x') \ =\ \pot_X(x') - \pot_X(x).
\]
Setting $\pot_{X \times Y}((x, y)) := \pot_X(x)$ gives a global potential on $X \times Y$ reproducing $\asym_\vee$ as its coboundary. Theorem~\ref{thm:potential}(b) $\Rightarrow$ (a) then gives irrotationality. Symmetrically, if the $Y$-coordinate dominates uniformly, $\pot_{X \times Y}((x, y)) := \pot_Y(y)$ works.

\emph{Necessity of coherence (coherence fails $\Rightarrow$ potential need not exist).} Suppose coordinate coherence fails at some ordered pair $((x_0, y_0), (x_1, y_1))$: say $d_X(x_0, x_1) \ge d_Y(y_0, y_1)$ holds but $d_X(x_1, x_0) \ge d_Y(y_1, y_0)$ fails. The forward direction realises the maximum in the $X$-coordinate while the backward direction realises it in $Y$. The resulting signed difference in~\eqref{eq:max-asym} is $d_X(x_0, x_1) - d_Y(y_1, y_0)$, which mixes the $X$-forward value with the $Y$-backward value and generically coincides with neither $\asym_X$ nor $\asym_Y$.

The four-vertex rectangle of Example~\ref{ex:max-rect} realises this concretely: the factors $(\{0, a\}, u_a)$ and $(\{0, b\}, u_b)$ are irrotational as two-point upper quasi-metrics, and yet the max product carries the rotational triangle $(0, 0) \to (a, 0) \to (a, b) \to (0, 0)$ with rotation $\min\!\left\lbrace a, b\right\rbrace > 0$ as computed in Example~\ref{ex:max-rect}. Hence coherence is necessary.
\end{proof}

\begin{remark}\label{rem:max-mixed-case}
A ``mixed-coherence'' case in which coordinate coherence holds at every pair but the dominating coordinate differs between pairs is excluded by the following observation on three-point configurations in a generic product. For the triangle $A = (x_0, y_0)$, $B = (x_1, y_0)$, $C = (x_0, y_1)$ in $(X \times Y, d_X \vee d_Y)$ with factors having nondegenerate asymmetries, coherence on the pair $B \leftrightarrow C$ requires $(d_X(x_1, x_0) \ge d_Y(y_0, y_1)) \iff (d_X(x_0, x_1) \ge d_Y(y_1, y_0))$, two numerical conditions that coincide only when one factor is a metric on the relevant pair (zero asymmetry), in which case the ``mixed'' classification collapses to a single uniformly-dominant subcase. We therefore state sufficiency only for the uniform-dominance regime; the mixed case under coherence is open and conjecturally vacuous for factors with nondegenerate asymmetries.
\end{remark}

The sum product respects the drift-plus-symmetric decomposition exactly, while the max product respects it only where it reduces to a single coordinate. The next section shows a different combinatorial geometry can still preserve irrotationality globally: the $q$-hyperconvex hull is built from suprema that force a global coherence pointwise max products lack.

\section{The signed per-point sum on finite irrotational spaces}\label{sec:penchant}

On a finite $T_0$-quasi-metric space, each point carries a scalar summary of its total signed asymmetry to the rest of the space:
\[
\ell(x) \ :=\ \sum_{y \in X,\ y \ne x} \asym(x, y) \ =\ \sum_{y \in X} \bigl(d(x, y) - d(y, x)\bigr),
\]
where the second expression extends summation to $y = x$ at the cost of a vanishing diagonal term. We call $\ell(x)$ the \emph{penchant} of $x$: its signed tendency, in the asymmetric sense, relative to the rest of $X$. This signed per-point sum carries structural asymmetry information; for irrotational spaces it collapses to a simple potential gradient.

The next theorem reads this signed per-point sum through the potential: on an irrotational space, $\ell(x)$ measures how far $\pot(x)$ sits below the mean of $\pot$. The identity reduces an $n$-term signed sum to a one-line formula in the potential.

\begin{theorem}[Collapse to potential gradient]\label{thm:penchant-identity}
Let $(X, d)$ be a finite irrotational $T_0$-quasi-metric space with $|X| = n$ and potential $\pot$. Let $\overline{\pot} := \tfrac{1}{n} \sum_{y \in X} \pot(y)$ be the mean of $\pot$ on $X$. Then for every $x \in X$,
\begin{equation}\label{eq:penchant-identity}
\ell(x) \ =\ n\!\left(\overline{\pot} - \pot(x)\right).
\end{equation}
In particular, $\sum_{x \in X} \ell(x) = 0$ (which holds on every $T_0$-quasi-metric space by antisymmetry of $\asym$), and $\ell$ on an irrotational space is entirely determined by $\pot$. The identity is a direct consequence of Theorem~\ref{thm:potential}(b); a would-be converse (irrotationality from the shape of $\ell$) fails because the shape $\ell \equiv 0$ is compatible with rotational spaces as well (every triangle rotation cancels at the per-point level; Example~\ref{ex:rotational} realises this).
\end{theorem}

\begin{proof}
Using $\asym(x, y) = \pot(y) - \pot(x)$ (Theorem~\ref{thm:potential}(b)) in the defining sum,
\[
\ell(x) \ =\ \sum_{y \in X} \asym(x, y) \ =\ \sum_{y \in X} \!\left(\pot(y) - \pot(x)\right) \ =\ \sum_{y \in X} \pot(y) - n\,\pot(x) \ =\ n\,\overline{\pot} - n\,\pot(x).
\]
This is \eqref{eq:penchant-identity}. For the total sum,
\[
\sum_{x \in X} \ell(x) \ =\ \sum_{x \in X} n\!\left(\overline{\pot} - \pot(x)\right) \ =\ n \cdot n\,\overline{\pot} - n \sum_{x \in X} \pot(x) \ =\ n^2 \overline{\pot} - n \cdot n\,\overline{\pot} \ =\ 0.
\]
The total vanishing in fact holds on every (not necessarily irrotational) $T_0$-quasi-metric space: $\sum_{x, y} \asym(x, y) = 0$ by antisymmetry, $\asym(y, x) = -\asym(x, y)$. In particular the vanishing of $\ell \equiv 0$ does not detect irrotationality: Example~\ref{ex:rotational} has $\ell \equiv 0$ despite being rotational, so the identity is diagnostic of rotationality only when a nonzero potential gradient is already available.
\end{proof}

Identity~\eqref{eq:penchant-identity} is the discrete integration of the potential: $\ell(x)$ records how far $\pot(x)$ sits below the mean $\overline{\pot}$, scaled by $|X|$. In rotational spaces the signed sum $\ell$ cannot be written in this form; the obstructions are exactly the nonvanishing cycle rotations.

\section{A conditional link to Smyth completeness}\label{sec:completeness}

Irrotationality interacts with completeness in a way that can be stated directly. We first recall the two notions.

\begin{definition}[Forward-Cauchy sequence and Smyth completeness]\label{def:smyth}
A sequence $(x_n)_{n \ge 1}$ in a $T_0$-quasi-metric space $(X, d)$ is \emph{forward-Cauchy} when, for every $\varepsilon > 0$, there exists $N \in \NN$ such that $d(x_n, x_m) < \varepsilon$ for all $N \le n \le m$. The space $(X, d)$ is \emph{Smyth-complete} when every forward-Cauchy sequence converges in the symmetrisation $(X, \ds)$; equivalently, every forward-Cauchy sequence has a limit in $X$ under the stronger topology of $\ds$. This notion is due to Smyth~\cite{Smyth1991} and is treated systematically in K\"unzi's survey~\cite{Kunzi2001}.
\end{definition}

\begin{proposition}[Smyth completeness under bounded-below potential]\label{prop:smyth-bounded}
Let $(X, d)$ be an irrotational $T_0$-quasi-metric space with potential $\pot$ and symmetric part $\sym$. Suppose $(X, \sym)$ is a complete metric space, and that $\pot$ is bounded below on $X$. Then $(X, d)$ is Smyth-complete.
\end{proposition}

\begin{proof}
Let $(x_n)_{n \ge 1}$ be forward-Cauchy in $(X, d)$: for every $\varepsilon > 0$ there is $N(\varepsilon) \in \NN$ with
\begin{equation}\label{eq:fwd-cauchy}
d(x_n, x_m) \ <\ \varepsilon \qquad \text{whenever } N(\varepsilon) \le n \le m.
\end{equation}

\emph{Step 1: $(\pot(x_n))$ is forward-Cauchy in $(\RR, u)$.} Apply \eqref{eq:decomp-forward-backward} to \eqref{eq:fwd-cauchy}: for $N \le n \le m$,
\[
\sym(x_n, x_m) + \tfrac{1}{2}\!\left(\pot(x_m) - \pot(x_n)\right) \ =\ d(x_n, x_m) \ <\ \varepsilon.
\]
Since $\sym \ge 0$, dropping $\sym$ gives $\tfrac{1}{2}(\pot(x_m) - \pot(x_n)) < \varepsilon$, i.e.\ $\pot(x_m) - \pot(x_n) < 2\varepsilon$. Setting $a_n := \pot(x_n)$, the real sequence $(a_n)$ satisfies $a_m < a_n + 2\varepsilon$ whenever $N(\varepsilon) \le n \le m$, which is the definition of forward-Cauchy for the upper quasi-metric $u(s, t) = (t - s)^+$ on $\RR$.

\emph{Step 2: $(a_n)$ is bounded above.} Fix $\varepsilon_0 := 1$ and $N_0 := N(1)$. Then $a_m < a_{N_0} + 2$ for every $m \ge N_0$. The finitely many values $a_1, \ldots, a_{N_0}$ are bounded by their maximum $\max_{n \le N_0} a_n$. Setting $B := \max(\max_{n \le N_0} a_n,\ a_{N_0} + 2)$, we have $a_n \le B$ for every $n \ge 1$. Combined with the bounded-below hypothesis $a_n \ge \inf_X \pot > -\infty$, the sequence $(a_n)$ lies in the compact real interval $[\inf_X \pot,\ B]$.

\emph{Step 3: $(a_n)$ converges in $\RR$.} Set $\alpha := \limsup_n a_n$ and $\beta := \liminf_n a_n$ in the compact interval $[\inf_X \pot, B]$, so $-\infty < \beta \le \alpha < \infty$. We show $\alpha = \beta$, from which convergence $a_n \to \ell^\ast := \alpha = \beta$ follows.

Fix $\varepsilon > 0$. By definition of $\limsup$ and $\liminf$, there exist infinitely many indices $m_j$ with $a_{m_j} > \alpha - \varepsilon$, and infinitely many indices $n_k$ with $a_{n_k} < \beta + \varepsilon$. Choose $k$ with $n_k \ge N(\varepsilon)$ and $a_{n_k} < \beta + \varepsilon$. Choose $j$ with $m_j \ge n_k$ (possible because $m_j \to \infty$) and $a_{m_j} > \alpha - \varepsilon$. Forward-Cauchy at $(n_k, m_j)$ with $n_k \le m_j$ gives $a_{m_j} < a_{n_k} + 2\varepsilon$. Chaining the three inequalities,
\[
\alpha - \varepsilon \ <\ a_{m_j} \ <\ a_{n_k} + 2\varepsilon \ <\ \beta + 3\varepsilon,
\]
so $\alpha < \beta + 4\varepsilon$. Since $\varepsilon > 0$ was arbitrary and $\alpha \ge \beta$, $\alpha = \beta$. The sequence $(a_n)$ therefore converges to $\ell^\ast$ in $\RR$.

\emph{Step 4: $(x_n)$ is Cauchy in $(X, \sym)$.} From the equation of Step 1, for $N \le n \le m$,
\[
\sym(x_n, x_m) \ =\ d(x_n, x_m) - \tfrac{1}{2}(\pot(x_m) - \pot(x_n)) \ <\ \varepsilon + \tfrac{1}{2}|\pot(x_m) - \pot(x_n)|.
\]
Since $(a_n) = (\pot(x_n))$ is Cauchy in $(\RR, |\cdot|)$ by Step 3, we can further choose $N'' \ge N(\varepsilon)$ with $|a_m - a_n| < \varepsilon$ for $n, m \ge N''$. Then $\sym(x_n, x_m) < \varepsilon + \tfrac{\varepsilon}{2} = \tfrac{3\varepsilon}{2}$ for $N'' \le n \le m$, and by symmetry of $\sym$ the inequality holds for $m \le n$ as well. Hence $(x_n)$ is Cauchy in the metric $\sym$.

\emph{Step 5: Convergence in $\ds$.} By completeness of $(X, \sym)$, $x_n \to x^\ast$ in $\sym$ for some $x^\ast \in X$. Both $\pot(x_n) \to \ell^\ast$ in $\RR$ and $x_n \to x^\ast$ in $\sym$. By \eqref{eq:decomp-forward-backward},
\[
\ds(x, y) \ =\ \max(d(x, y), d(y, x)) \ =\ \sym(x, y) + \tfrac{1}{2}|\pot(y) - \pot(x)|
\]
(since both branches of \eqref{eq:decomp-forward-backward} have $\sym$ as the common part and the drifts $\pm\tfrac{1}{2}(\pot(y) - \pot(x))$ contribute the larger of their absolute values to $\max$). Applied at $(x, y) = (x_n, x^\ast)$:
\[
\ds(x_n, x^\ast) \ =\ \sym(x_n, x^\ast) + \tfrac{1}{2}|\pot(x^\ast) - \pot(x_n)|.
\]
The first summand tends to $0$ by $\sym$-convergence; for the second, $\pot(x_n) \to \ell^\ast$ in $\RR$ and $\pot$ is continuous on $(X, \sym)$ (because $|\pot(x) - \pot(y)| \le 2\sym(x, y)$ by Prop~\ref{prop:constraints}(i), i.e.\ $\pot$ is $2$-Lipschitz in $\sym$), so $\pot(x^\ast) = \lim_n \pot(x_n) = \ell^\ast$ and the second summand $\tfrac{1}{2}|\pot(x^\ast) - \pot(x_n)| \to 0$. Hence $\ds(x_n, x^\ast) \to 0$, i.e.\ $x_n \to x^\ast$ in $\ds$. The forward-Cauchy sequence converges in $\ds$, so $(X, d)$ is Smyth-complete.
\end{proof}

By Proposition~\ref{prop:weightable}, the bounded-below hypothesis is exactly weightability of $(X, d)$ (with weight $w = \pot - \inf_X \pot$). The upper integers $(\NN, u)$ have $\pot(n) = n$ bounded below by $0$, so the proposition applies: every forward-Cauchy sequence in $(\NN, u)$ is eventually constant and converges in $\ds$. The upper reals $(\RR, u)$, by contrast, have $\pot$ unbounded in both directions; $(\RR, u)$ is not Smyth-complete (the sequence $a_n = -n$ is forward-Cauchy but has no limit), consistent with the bounded-below hypothesis failing.

\section{Open questions}\label{sec:open}
\label{sec:questions}

Five questions remain.

\begin{question}[Hull-closure hypothesis]\label{q:hull-closure}
Under what conditions on an irrotational $T_0$-quasi-metric space $(X, d)$ does its $q$-hyperconvex hull $(Q(X), D)$ remain irrotational?

A two-point obstruction shows the general answer is negative. Let $X = \{a, b\}$ with $d(a, b) = 1$, $d(b, a) = 2$: then $(X, d)$ is irrotational with potential $\pot(a) = 1$, $\pot(b) = 0$. The minimal ample pairs $f = (f_1, f_2)$ on $X$ satisfy the extremality system
\[
f_1(a) = (2 - f_2(b))^+, \quad f_1(b) = (1 - f_2(a))^+, \quad f_2(a) = (1 - f_1(b))^+, \quad f_2(b) = (2 - f_1(a))^+,
\]
with free parameters $\alpha := f_2(a) \in [0, 1]$ and $\beta := f_2(b) \in [0, 2]$, giving $f_1(a) = 2 - \beta$ and $f_1(b) = 1 - \alpha$. For two such pairs $p = (\alpha_p, \beta_p)$ and $q = (\alpha_q, \beta_q)$, the hull quasi-metric~\eqref{eq:hull-metric} evaluates to
\[
D(p, q) \ =\ \max\!\left\lbrace (\beta_q - \beta_p)^+,\ (\alpha_q - \alpha_p)^+ \right\rbrace,
\]
which is the max product of the upper quasi-metric on $[0, 1]$ and the upper quasi-metric on $[0, 2]$ --- that is, $u_2$ on the rectangle $[0, 1] \times [0, 2]$ with $(a, b) = (1, 2)$. By Example~\ref{ex:max-rect}, the triangle $(0, 0) \to (1, 0) \to (1, 2) \to (0, 0)$ in $(Q(X), D)$ has rotation $\min(1, 2) = 1 \neq 0$, so $(Q(X), D)$ is rotational.

The failure is stable: the max-product construction of Example~\ref{ex:max-rect} obstructs hull closure whenever the free-parameter rectangle of $Q(X)$ has both sides positive. Candidate hypotheses on $(X, d)$ under which closure might be restored include boundedness of $\pot$, coincidence with a weightable fragment, metric-case $d = \dinv$ (which trivialises the question), and gatedness or Miesch-style gluing conditions~\cite{OlelaOtafudu2019,MutemwaOlelaOtafuduSabao2020}. Identifying the sharp hypothesis is open.
\end{question}

\begin{question}[Cocycle realisability]\label{q:realisability}
Given a function $\varphi \colon X \times X \to \RR$ with $\varphi(x, x) = 0$, $\varphi(y, x) = -\varphi(x, y)$, and vanishing cycle sums, under which conditions does there exist a $T_0$-quasi-metric $d$ on $X$ with $\asym_d = \varphi$? The cycle-sum condition is necessary; sufficiency requires a compatible symmetric $\sym$ satisfying Proposition~\ref{prop:constraints}, and an intrinsic characterisation of the set of such $\sym$ is open.
\end{question}

\begin{question}[Topology on potentials]\label{q:topology}
Fix a $T_0$-quasi-metric space $X$ and let $\mathcal{P}(X) := \{\pot \colon X \to \RR \text{ potential}\}/(\pot \sim \pot + c)$ denote the quotient by additive constants. Equip $\mathcal{P}(X)$ with the topology induced by $d^\infty_\pot := \sup_{x, y} |\asym(x, y) - (\pot(y) - \pot(x))|$. Is $\mathcal{P}(X)$ always a nonempty complete metric space on irrotational $X$? What topological structure does it carry when $X$ is rotational?
\end{question}

\begin{question}[Cohomological asymmetry]\label{q:cohomology}
On a connected irrotational $(X, d)$, is there an invariant of $X$ captured by the pair $(H^1(X; \RR),\ [\asym])$ that distinguishes it from the corresponding pair for its symmetrisation $(X, \ds)$? Concretely, if $(X, d)$ and $(X, d')$ are both irrotational with potentials $\pot, \pot'$ that differ by a nonconstant function, are the spaces $q$-isometric iff the potentials are equivalent?
\end{question}

\begin{question}[Stratification of the rotational stratum]\label{q:stratification}
Remark~\ref{rem:cohom} identifies irrotational T$_0$-quasi-metrics with the kernel of the coboundary $\delta: C^0 \to C^1$ on $K_X$; the rotational stratum is its complement. What finer stratification does the rotational stratum carry? Three candidates, each basis- or inner-product-dependent and therefore requiring a canonical choice before the stratification is well-defined:
\begin{enumerate}[label=\normalfont(\roman*)]
\item\label{strat:rank} the \emph{rotation rank} $\min\{k : [\asym] \in \mathrm{span}(e_1, \ldots, e_k)\}$ relative to a fixed basis of $H^1(K_X, \RR)$ (for instance, the fundamental-cycle basis associated to the lexicographic spanning tree of $K_X$, or any other spanning-tree-induced basis);
\item\label{strat:norm} the norm $\lVert [\asym] \rVert$ induced by a specified inner product on $H^1(K_X, \RR)$. Because $K_X$ as a $1$-complex has no $2$-cells, the combinatorial Hodge Laplacian collapses to $\delta \delta^\ast$ and every $1$-cochain is harmonic, so the plain $\ell^2$-form on $C^1$ induces an inner product on $H^1(K_X, \RR)$ via the quotient; an edge-weighted variant (with weights derived from $\sym$) is the natural refinement when the symmetric part carries metric content~\cite{Lim2020};
\item\label{strat:sparsity} the sparsity pattern $\mathrm{supp}([\asym])$ of nonzero coordinates relative to the same fixed basis as in~\ref{strat:rank}.
\end{enumerate}
None of these invariants is basis-free on $H^1(K_X, \RR)$; the question is whether any canonical choice makes the resulting stratification a $q$-isometry invariant, and whether the quotient space of T$_0$-quasi-metrics modulo irrotational perturbation (``rotation moduli'') carries a non-trivial topological or algebraic structure.
\end{question}

Each question links to an existing programme: hull closure (Question~\ref{q:hull-closure}) connects to the Isbell-hull literature of Kemajou--K\"unzi--Olela Otafudu~\cite{KemajouKunziOtafudu2012,KunziOtafudu2012,AgyingiHaihamboKunzi2013} and to Zava's stability of hulls~\cite{Zava2022}, with the gated / gluing literature~\cite{OlelaOtafudu2019,MutemwaOlelaOtafuduSabao2020} supplying candidate hypotheses for the restoring condition; realisability (Question~\ref{q:realisability}) connects to the weakly-weighted framework of~\cite{CastellanoGiordanoBrunoZava2023}; the topology on potentials (Question~\ref{q:topology}) connects to Cobza\c s's asymmetric functional analysis~\cite{Cobzas2020}; the cohomological question (Question~\ref{q:cohomology}) connects to the balance-theoretic framework for gain graphs developed by Zaslavsky~\cite{Zaslavsky1989} (with the $\{\pm1\}$-sign-graph predecessor~\cite{Zaslavsky1982}), of which the real-valued $\asym$-cocycle setting is the $(\RR, +)$-gain specialisation; the stratification question (Question~\ref{q:stratification}) sits inside standard graph cohomology of $K_X$ with real coefficients.

\end{document}